\documentclass[11pt]{article}
\usepackage[T1]{fontenc}
\usepackage{lmodern}
\usepackage{amsmath,amssymb,amsthm,mathtools}
\usepackage[margin=1in]{geometry}
\usepackage{microtype}
\usepackage{authblk}
\usepackage[hidelinks]{hyperref}
\hypersetup{pdftitle={Openness of the Validity Set for Optimal Gradient Regularity of the Inhomogeneous p-Laplace Equation},pdfauthor={Dongjing Ma, Peihe Wang, Hua Zhu},pdfsubject={Nonlinear elliptic regularity},pdfkeywords={inhomogeneous p-Laplace equation, optimal gradient regularity, openness}}
\numberwithin{equation}{section}
\newtheorem{theorem}{Theorem}[section]
\newtheorem{proposition}[theorem]{Proposition}
\newtheorem{lemma}[theorem]{Lemma}
\newtheorem{corollary}[theorem]{Corollary}
\theoremstyle{definition}
\newtheorem{definition}[theorem]{Definition}
\theoremstyle{remark}
\newtheorem{remark}[theorem]{Remark}
\newcommand{\R}{\mathbb R}
\newcommand{\dd}{\,\mathrm d}
\newcommand{\diver}{\operatorname{div}}

\newcommand{\Pp}{\mathcal P_n}
\newcommand{\Sp}{\mathcal S_n}
\newcommand{\Gp}{\mathcal G_n}
\newcommand{\Ip}{\mathcal I_n}
\newcommand{\ap}{\alpha_p}
\newcommand{\Aclass}{\mathcal A_p}
\newcommand{\norm}[1]{\left\lVert#1\right\rVert}
\newcommand{\seminorm}[2]{\left[#1\right]_{#2}}
\allowdisplaybreaks[2]
\title{The $C^{p'}$-Regularity Conjecture and
the Strict H\"older Exponent Gap}
\author[1]{Dongjing Ma\thanks{E-mail: \href{mailto:3261019581@qq.com}{3261019581@qq.com}}}
\author[1]{Peihe Wang\thanks{E-mail: \href{mailto:peihewang@hotmail.com}{peihewang@hotmail.com}}}
\author[2]{Hua Zhu\thanks{E-mail: \href{mailto:zhuhmaths@mail.ustc.edu.cn}{zhuhmaths@mail.ustc.edu.cn}}	}

\affil[1]{School of Mathematical Sciences, Qufu Normal University, Qufu 273165, Shandong Province, People's Republic of China}
\affil[2]{School of Mathematics and Physics, Southwest University of Science and Technology, Mianyang 621010, Sichuan Province, People's Republic of China}

\date{}

\begin{document}
\maketitle

\begin{abstract}
Fix $n\geq2$. For $p>2$, set $\ap=1/(p-1)$. Let $\Pp(p)$ denote the
property that every local weak solution of $-\Delta_p u=f$ with locally
bounded $f$ belongs to $C^{1,\ap}_{\mathrm{loc}}$. Let $\Sp(p)$ denote
the property that there exist $\sigma\in(\ap,1)$ and $C<\infty$ such that
every bounded weak $p$-harmonic function $h$ in $B_1$ satisfies
\[
 \seminorm{Dh}{C^{0,\sigma}(B_{1/2})}
 \leq C\norm{h}_{L^\infty(B_1)}.
\]
We prove that $\Pp(p)$ and $\Sp(p)$ are equivalent for each $p>2$. Define
\[
 \Gp=\{p\in(2,\infty):\Pp(p)\text{ holds}\}.
\]
We show that $\Gp$ is relatively open in $(2,\infty)$, with a common
exponent and constant in the homogeneous estimate near each $p_0\in\Gp$.
The near-$2$ result of Lee and Lee gives $(2,2+\varepsilon_n)\subset\Gp$
for some $\varepsilon_n>0$. Thus nonemptiness and openness, the first
two steps of a continuation argument in $p$, are established.
\end{abstract}



\section{Introduction}
Let $\Omega\subset\R^n$ be open, with $n\geq2$, and let $p>2$. We consider
the equation
\begin{equation}\label{eq:inhomogeneous-p-laplace}
 -\Delta_p u=f\quad\text{in }\Omega,
 \qquad f\in L^\infty_{\mathrm{loc}}(\Omega),
\end{equation}
where $\Delta_p u=\diver\bigl(|Du|^{p-2}Du\bigr)$. Solutions with $f=0$
are called $p$-harmonic. The linearization of the flux degenerates at
points where $Du=0$. Classical interior estimates give local
$C^{1,\gamma}$ regularity for some $\gamma>0$ depending on the dimension
and the structural parameters (Proposition~\ref{prop:classical}).
Foundational work includes Uhlenbeck's treatment of nonlinear elliptic
systems and the scalar estimates of DiBenedetto and Tolksdorf
\cite{Uhlenbeck,DiBenedetto,Tolksdorf}.

The optimal gradient regularity conjecture asks whether one can take
\begin{equation}\label{eq:alpha}
 \ap=\frac{1}{p-1}.
\end{equation}
It is also known as the $C^{p'}$-regularity conjecture, where
$p'=p/(p-1)=1+\ap$. The exponent $\ap$ is an upper bound for general
locally bounded forcing. To see this, set
\[
 u_0(x)=-\frac{n^{-1/(p-1)}}{1+\ap}|x|^{1+\ap}.
\]
For $x\ne0$, direct differentiation gives
\begin{align*}
 Du_0(x)&=-n^{-1/(p-1)}|x|^{\ap-1}x,\\
 |Du_0(x)|^{p-2}Du_0(x)&=-\frac{x}{n}.
\end{align*}
The gradient extends continuously with $Du_0(0)=0$, and the flux identity
gives $-\Delta_pu_0=1$ in the weak sense. For any $\sigma>\ap$ and unit
vector $e$,
\[
 \frac{|Du_0(re)-Du_0(0)|}{r^\sigma}
 =n^{-1/(p-1)}r^{\ap-\sigma}\longrightarrow\infty
 \qquad(r\downarrow0).
\]

In the plane, Iwaniec and Manfredi identified the sharp gradient
H\"older exponent for $p$-harmonic functions \cite{IwaniecManfredi}.
The estimates of Baernstein and Kovalev give quantitative control for
planar elliptic equations \cite{BaernsteinKovalev}. Ara\'ujo, Teixeira
and Urbano used these estimates to obtain a uniform homogeneous exponent
strictly above $\ap$ and to prove the inhomogeneous endpoint in dimension
two \cite[Proposition~2 and Theorem~1]{ATU}. Lindgren and Lindqvist
obtained sharp planar estimates for forcing in $L^q$, $2<q<\infty$
\cite{LindgrenLindqvist}. Da Silva studied the planar conjecture using
a priori estimates \cite{DaSilva}.

Approximation by $p$-harmonic functions is a method for studying
regularity in degenerate elliptic equations \cite{DuzaarMingione}.
The higher-dimensional transfer theorem of Ara\'ujo, Teixeira and
Urbano applies in any fixed dimension \cite[Theorem~2]{ATUhigher}.
In the form used here, it gives local $C^{1,\ap}$ regularity for
\eqref{eq:inhomogeneous-p-laplace} whenever bounded $p$-harmonic
functions satisfy a uniform interior gradient estimate at an exponent
strictly greater than $\ap$.

Pimentel, Rampasso and Santos proved local $C^{1,\gamma}$ regularity
for any prescribed $\gamma\in(0,1)$ when $p$ is sufficiently close to
$2$, with a parameter interval depending on $n$ and $\gamma$
\cite{PimentelRampassoSantos}. In a preprint, Lee and Lee prove the
endpoint for $2<p<2+\varepsilon_n$ in each fixed dimension
\cite[Theorem~1.2]{LeeLee}. A preprint by the present authors treats
all sufficiently large $p$ in dimensions $n\geq3$ through a growth
rigidity theorem for entire $p$-harmonic functions
\cite[Theorems~1.1 and~1.2]{MaWangZhuLarge}. For axially symmetric
solutions, Oh's preprint gives the endpoint for all $p>2$ in
dimensions $n\geq3$ \cite[Theorem~1.1]{OhAxial}.

We prove the converse of the homogeneous-to-inhomogeneous transfer.
At any fixed $p>2$ where the qualitative inhomogeneous endpoint property
holds, it yields a uniform homogeneous estimate with exponent strictly
above $\ap$. A weighted Hessian bound controls the change in the
$p$-Laplacian under logarithmic radial stretching around a critical
point. Applying the endpoint property to the stretched function shows
that the original gradient has vanishing H\"older quotient at the
critical exponent. We retain the affine gradient as a parameter in a
compact family of normalized equations. A finite set of scales gives
strict decay at the base exponent, and compactness shows that the same
scales work for nearby exponents. A single iteration then proves the
strict homogeneous estimate throughout a neighborhood of the base
exponent. This supplies the openness step in a continuation argument
starting from the interval near $2$.

\section{Main results}
Throughout the paper, $n\geq2$ is fixed. We write $B_r(x)$ for the
open Euclidean ball of radius $r$ centered at $x$ and $B_r=B_r(0)$.
All solutions are understood in the weak sense specified in
\eqref{eq:weak}.

\begin{definition}\label{def:properties}
For $p>2$, the property $\Pp(p)$ holds if, for every open
$\Omega\subset\R^n$, each $u\in W^{1,p}_{\mathrm{loc}}(\Omega)$ solving
\eqref{eq:inhomogeneous-p-laplace} has a representative in
$C^{1,\ap}_{\mathrm{loc}}(\Omega)$.

The property $\Sp(p)$ holds if there are $\sigma\in(\ap,1)$ and a
finite constant $C$ such that every bounded weak $p$-harmonic function
$h$ in $B_1$ satisfies
\begin{equation}\label{eq:strict}
 \seminorm{Dh}{C^{0,\sigma}(B_{1/2})}
 \leq C\norm{h}_{L^\infty(B_1)}.
\end{equation}
The exponent and constant can be chosen in terms of $n$ and $p$ and
are uniform over $h$.
\end{definition}

\begin{theorem}[Endpoint self-improvement]\label{thm:equiv}
For every $n\geq2$ and every finite $p>2$,
\begin{equation}\label{eq:equiv}
 \Pp(p)\quad\Longleftrightarrow\quad\Sp(p).
\end{equation}
\end{theorem}

\begin{theorem}[Openness and a uniform homogeneous estimate]\label{thm:open}
The set
\begin{equation}\label{eq:G}
 \Gp=\{p\in(2,\infty):\Pp(p)\text{ holds}\}
\end{equation}
is relatively open in $(2,\infty)$. For each $p_0\in\Gp$, there
exist $\delta>0$, $\sigma\in(0,1)$ and $C<\infty$ such that
\begin{equation}\label{eq:margin}
 p>2\quad\text{and}\quad \sigma>\ap
 \qquad\text{whenever }|p-p_0|<\delta.
\end{equation}
For every such $p$, estimate \eqref{eq:strict} holds with the same
$\sigma$ and $C$ for all bounded weak $p$-harmonic functions in $B_1$.
\end{theorem}

\begin{corollary}[Initial interval of validity]\label{cor:I}
The set
\begin{equation}\label{eq:I}
 \Ip=\{t>2:\Pp(p)\text{ holds for every }p\in(2,t]\}
\end{equation}
is relatively open in $(2,\infty)$. If $\Ip$ is nonempty and
$p_*=\sup\Ip<\infty$, then $\Ip=(2,p_*)$ and $p_*\notin\Gp$.
\end{corollary}

\begin{corollary}[Liouville theorem at critical gradient growth]\label{cor:liouville}
Let $p\in\Gp$ and let $h$ be an entire weak $p$-harmonic function. If
there is a finite constant $K$ such that
\begin{equation}\label{eq:liouvillegrowth}
 |Dh(x)|\leq K(1+|x|)^{\ap}\qquad(x\in\R^n),
\end{equation}
then $h$ is affine.
\end{corollary}

\section{Preliminaries}
\subsection{Notation, weak formulation, and scaling}
For a vector-valued function $v$ on a set $E$ and $0<\theta<1$, write
\[
 \seminorm{v}{C^{0,\theta}(E)}
 =\sup_{\substack{x,y\in E\\x\ne y}}
 \frac{|v(x)-v(y)|}{|x-y|^\theta}.
\]
We write $D$ for the gradient or derivative and $D^2$ for the Hessian.
For matrices, $M:N=\operatorname{tr}(M^{\mathsf T}N)$ is the Frobenius
pairing and $|M|$ is the Frobenius norm. We write $\norm{M}_{\mathrm{op}}$
for the operator norm. The constant $C$ may change from one estimate to
the next. Its parameter dependence is specified where needed.

Set
\begin{equation}\label{eq:flux}
 A_p(z)=|z|^{p-2}z,\qquad A_p(0)=0.
\end{equation}
A function $u\in W^{1,p}_{\mathrm{loc}}(\Omega)$ solves
\eqref{eq:inhomogeneous-p-laplace} weakly if
\begin{equation}\label{eq:weak}
 \int_\Omega A_p(Du)\cdot D\varphi\dd x
 =\int_\Omega f\varphi\dd x,
 \qquad \varphi\in C_c^\infty(\Omega).
\end{equation}
For $z\ne0$, differentiating the flux gives
\begin{equation}\label{eq:DA}
 DA_p(z)=|z|^{p-2}\left(I+(p-2)\frac{z\otimes z}{|z|^2}\right).
\end{equation}
The eigenvalues of the matrix in parentheses are $p-1$ in the direction
of $z$ and $1$ on its orthogonal complement. Thus, for every
$\zeta\in\R^n$,
\begin{equation}\label{eq:ellipticity}
 |z|^{p-2}|\zeta|^2\leq DA_p(z)\zeta\cdot\zeta
 \leq(p-1)|z|^{p-2}|\zeta|^2.
\end{equation}
At $z=0$, the derivative is zero because $p>2$. The homogeneity relation
$DA_p(az)=a^{p-2}DA_p(z)$ holds for $a>0$.
For $z\ne0$ and $1\leq i,j,\ell\leq n$, differentiating the entries of
\eqref{eq:DA} gives
\begin{align}
 \partial_{z_\ell}(DA_p(z))_{ij}
 &= (p-2)|z|^{p-4}
    (z_\ell\delta_{ij}+z_j\delta_{i\ell}+z_i\delta_{j\ell})\notag\\
 &\quad+(p-2)(p-4)|z|^{p-6}z_i z_j z_\ell.
 \label{eq:DDA}
\end{align}
Both terms are bounded in norm by $C_{n,p}|z|^{p-3}$. When $2<p<3$,
we use this derivative bound on segments that stay away from zero.

Suppose that $h$ solves $-\Delta_p h=f$ weakly in $\Omega$. For
$x_0\in\Omega$, $R>0$, and $c>0$, set
\[
 H(x)=\frac{h(x_0+Rx)-h(x_0)}{Rc},\qquad
 \Omega_R=\{x:x_0+Rx\in\Omega\}.
\]
Here $h(x_0)$ is the value of the continuous representative supplied by
Proposition~\ref{prop:classical} below.
Given $\varphi\in C_c^\infty(\Omega_R)$, define
$\psi(y)=\varphi((y-x_0)/R)$. Then $DH(x)=c^{-1}Dh(x_0+Rx)$ and
$D\varphi(x)=R D\psi(x_0+Rx)$. Using the degree-$p-1$ homogeneity of
$A_p$ and changing variables, we obtain
\begin{align}
 \int_{\Omega_R} A_p(DH)\cdot D\varphi\dd x
 &=c^{1-p}R^{1-n}\int_\Omega A_p(Dh)\cdot D\psi\dd y\notag\\
 &=c^{1-p}R^{1-n}\int_\Omega f\psi\dd y\notag\\
 &=Rc^{1-p}\int_{\Omega_R}f(x_0+Rx)\varphi(x)\dd x.
 \label{eq:scalingweak}
\end{align}
It follows that $-\Delta_p H=Rc^{1-p}f(x_0+R\,\cdot)$. In particular,
these rescalings preserve $p$-harmonicity. When a nonconstant affine
function is subtracted, its gradient must be retained as a shift in
the flux.

\subsection{Classical interior estimates}
\begin{proposition}[Interior gradient estimates]\label{prop:classical}
Let $J\subset(2,\infty)$ be a compact interval. There exist
$\gamma\in(0,1)$ and $C<\infty$, depending only on $n$ and $J$, such
that every bounded $p$-harmonic function $h$ in $B_1$, with $p\in J$,
satisfies
\begin{equation}\label{eq:classical}
 \norm{Dh}_{L^\infty(B_{3/4})}
 +\seminorm{Dh}{C^{0,\gamma}(B_{3/4})}
 \leq C\norm{h}_{L^\infty(B_1)}.
\end{equation}
For fixed $p>2$, weak solutions of \eqref{eq:inhomogeneous-p-laplace}
with locally bounded right-hand side belong to $C^{1,\eta}_{\mathrm{loc}}$
for some $\eta\in(0,1)$. On the open set where $Dh\ne0$, a $p$-harmonic
function $h$ is smooth and its first derivatives satisfy
\begin{equation}\label{eq:lin}
 \diver\bigl(DA_p(Dh)D h_i\bigr)=0,
 \qquad h_i=\partial_i h.
\end{equation}
\end{proposition}
\begin{proof}
Danielli and Petrosyan \cite[Lemma~2.5]{DP} give a $C^{1,\gamma}$ bound
on $B_{1/2}$ for bounded $p$-harmonic functions on $B_1$. Their estimate
is uniform on $[1+\mu,1+1/\mu]$, which contains $J$ for
$\mu=(\max J-1)^{-1}$. Set $M=\norm{h}_{L^\infty(B_1)}$. If $M=0$,
\eqref{eq:classical} is immediate. Otherwise apply the bound to
$w_x(z)=h(x+z/4)/M$ for $x\in B_{3/4}$. Since $w_x$ is $p$-harmonic on
$B_1$, $\norm{w_x}_{L^\infty(B_1)}\leq1$, and
$Dw_x(z)=(4M)^{-1}Dh(x+z/4)$, this gives a gradient bound at $x$
and a H\"older bound for $|x-y|<1/8$, both proportional to $M$.
For $|x-y|\geq1/8$, the gradient bound controls the quotient by
$2\cdot8^\gamma\norm{Dh}_{L^\infty(B_{3/4})}$.

Now fix $p>2$ and restrict a weak solution to a ball compactly
contained in $\Omega$. It is in $W^{1,p}$ there, and the forcing belongs
to $L^{2n}$. In the interior theorem of Ara\'ujo and Zhang
\cite[Theorem~1.1]{AraujoZhang}, take $q=2n$ and coefficient modulus
$\omega\equiv0$. The growth and ellipticity hypotheses follow from
\eqref{eq:flux}--\eqref{eq:ellipticity}, since
$|A_p(z)|+|DA_p(z)|\,|z|\leq C_{n,p}|z|^{p-1}$. The theorem yields
local H\"older continuity of $Du$ with a positive exponent.

Near each point where $Dh\ne0$, choose a ball on which the gradients
lie in a fixed compact convex subset of $\R^n\setminus\{0\}$. On a
smaller ball, the difference quotients
$h_{i,t}(x)=(h(x+t e_i)-h(x))/t$ solve a homogeneous divergence-form
equation. Its matrix is the average of $DA_p$ along the segment
joining $Dh(x)$ to $Dh(x+t e_i)$. By \eqref{eq:ellipticity} and
$h\in C^{1,\eta}_{\mathrm{loc}}$, these matrices are uniformly
elliptic and bounded in $C^{0,\eta}$ for small $|t|$. Each $h_{i,t}$
is $C^{1,\eta}$ on compact subballs and is uniformly bounded by
the local supremum of $|Dh|$. The interior Schauder estimate
\cite[Theorem~2.28]{FRRO} therefore bounds $h_{i,t}$ in $C^{1,\eta}$
on a smaller ball, uniformly in $t$. The quotients converge
uniformly to $h_i$, and along a subsequence they converge in $C^1$
on compact subballs. Since the matrices converge to $DA_p(Dh)$,
passing to the weak equation gives \eqref{eq:lin}. This also gives
$h\in C^{2,\eta}$ locally. If $h\in C^{k+1,\eta}$ locally, the same
matrices have uniform local $C^{k,\eta}$ bounds. Applying the
higher-order Schauder estimate to $h_{i,t}$ and passing to the
limit gives $h\in C^{k+2,\eta}$ locally
\cite[Corollary~2.29]{FRRO}. Iteration yields smoothness.
\end{proof}

For a bounded scalar weak solution $v\in W^{1,2}_{\mathrm{loc}}(B_1)$
of $\diver(B(x)Dv)=0$, with $B$ bounded, measurable, symmetric, and
uniformly elliptic, the De Giorgi--Nash estimate controls the
$C^{0,\gamma}$ norm of $v$ on $B_{1/2}$ by its $L^\infty(B_1)$ norm.
This follows by interior rescaling and bounding the $L^2$ norm by
the supremum norm. The exponent and constant depend only on the
dimension and the ellipticity bounds \cite[Theorems~3.7 and~3.17]{FRRO}.
If $B\in C^{0,\theta}(B_1)$ and $v\in C^{1,\theta}_{\mathrm{loc}}(B_1)$,
the interior divergence-form Schauder estimate gives
\begin{equation}\label{eq:schauder}
 \norm{Dv}_{L^\infty(B_{1/2})}
 \leq C\norm{v}_{L^\infty(B_1)},
\end{equation}
where $C$ depends also on $\theta$ and $\norm{B}_{C^{0,\theta}(B_1)}$
\cite[Theorem~2.28]{FRRO}.

\subsection{Transfer of homogeneous regularity}
\begin{proposition}[Regularity transfer]\label{prop:ATU}
Fix $n\geq2$ and $p>2$. Suppose that, for some $\sigma\in(\ap,1)$,
bounded $p$-harmonic functions in $B_1$ satisfy \eqref{eq:strict}
with a constant independent of the function. Then weak solutions
of \eqref{eq:inhomogeneous-p-laplace} with bounded right-hand side
belong to $C^{1,\ap}_{\mathrm{loc}}$.
\end{proposition}
\begin{proof}
Use the trivial property in the theorem of Ara\'ujo, Teixeira and
Urbano \cite[Definition~1 and Theorem~2]{ATUhigher}. This property is
$C^1$-closed and invariant under their rescalings, so the tangential
class consists of all $p$-harmonic functions. For a comparison
function $h$ on $B_s$, with $s=1$ or $s=1/2$, apply \eqref{eq:strict}
to $h(s\,\cdot)$ and integrate the gradient difference along radii.
For $0<r<s/2$ this gives
\[
 \sup_{z\in B_r}|h(z)-h(0)-Dh(0)\cdot z|
 \leq \frac{C}{1+\sigma}\norm{h}_{L^\infty(B_s)}(r/s)^{1+\sigma}.
\]
For any $\beta\in(\ap,\sigma)$, the remainder normalized by
$\norm{h}_{L^\infty(B_s)}r^{1+\beta}$ tends uniformly to zero for
nonzero $h$. Thus the normalized Taylor-remainder threshold $\alpha_M$
in their Definition~1 satisfies $\alpha_M\geq\beta>\ap$, and
Theorem~2 applies with $\gamma=\ap$.

Fix $B_{2R}(x_*)\Subset\Omega$. Apply Theorem~2 to $u(x+R\,\cdot)$ on
$B_1$ for each $x\in B_R(x_*)$. Its $L^p(B_1)$ norm is bounded by
$R^{-n/p}\norm{u}_{L^p(B_{2R}(x_*))}$, and the forcing norm by
$R^p\norm{f}_{L^\infty(B_{2R}(x_*))}$. Consequently, for
$P_x(z)=u(x)+Du(x)\cdot(z-x)$ there are $M<\infty$ and $0<r_1<R$,
independent of $x$, such that
\[
 |u(z)-P_x(z)|\leq M|z-x|^{1+\ap}
 \qquad (|z-x|<r_1).
\]
Take $x,y\in B_R(x_*)$ with $0<d=|x-y|<r_1/2$ and put $z=y+de$
for a unit vector $e$. Then $|z-x|\leq2d$ and $P_y(y)=u(y)$, so
\begin{align*}
 d\bigl|(Du(x)-Du(y))\cdot e\bigr|
 &\leq |P_x(z)-u(z)|+|u(z)-P_y(z)|+|P_x(y)-u(y)|\\
 &\leq (2^{1+\ap}+2)M d^{1+\ap}.
\end{align*}
Taking the supremum over $e$ gives the gradient estimate for close
pairs. The local bound for $Du$ controls the other pairs.
\end{proof}

\section{Proofs of the main theorems}
\subsection{A weighted Hessian estimate}
\begin{lemma}\label{lem:hessian}
Let $h$ be $p$-harmonic in $B_1$ with $Dh\in C^{0,\ap}(\overline B_{3/4})$.
Set
\begin{equation}\label{eq:K}
 K=1+\norm{Dh}_{L^\infty(B_{3/4})}
   +\seminorm{Dh}{C^{0,\ap}(B_{3/4})}.
\end{equation}
For every $y\in B_{1/2}$ with $Dh(y)\ne0$,
\begin{equation}\label{eq:hessian}
 |Dh(y)|^{p-2}|D^2h(y)|\leq C_{n,p}K^{p-1}.
\end{equation}
\end{lemma}
\begin{proof}
Fix $y\in B_{1/2}$ with $g=|Dh(y)|>0$. Put
\[
 \rho=\left(\frac{g}{4K}\right)^{1/\ap},
 \qquad H(x)=\frac{h(y+\rho x)-h(y)}{\rho g}
 \quad (x\in B_1).
\]
Since $g\leq K$ and $1/\ap>1$, we have $\rho<1/4$ and
$B_\rho(y)\subset B_{3/4}$. The scaling law \eqref{eq:scalingweak}
makes $H$ $p$-harmonic in $B_1$. Its gradient satisfies
\begin{align*}
 \left|DH(x)-\frac{Dh(y)}g\right|&\leq\frac{K\rho^\ap}g=\frac14,\\
 \seminorm{DH}{C^{0,\ap}(B_1)}&\leq\frac14.
\end{align*}
The gradients of $H$ are therefore contained in a convex ball on which
$3/4\leq|z|\leq5/4$. For $B_H=DA_p(DH)$, \eqref{eq:ellipticity}
gives ellipticity constants depending only on $p$. Estimate
\eqref{eq:DDA} along segments in the same ball gives
\[
 |B_H(x)-B_H(x')|\leq C_{n,p}|DH(x)-DH(x')|
 \leq C_{n,p}|x-x'|^\ap .
\]
Because $DH$ stays away from zero, \eqref{eq:lin} applies to
$H_i=\partial_i H$. Using \eqref{eq:schauder} for each $H_i$ yields
\[
 |D^2H(0)|^2=\sum_{i=1}^n |DH_i(0)|^2
 \leq C_{n,p}\sum_{i=1}^n \norm{H_i}_{L^\infty(B_1)}^2
 \leq C_{n,p}.
\]
Rescaling and using $1/\ap=p-1$ now give
\[
 g^{p-2}|D^2h(y)|=\frac{g^{p-1}}{\rho}|D^2H(0)|
 \leq C_{n,p}K^{p-1}.
\]
\end{proof}

\subsection{Logarithmic stretching at a critical point}
\begin{proposition}[Vanishing critical H\"older quotient]\label{prop:little}
Assume $\Pp(p)$, and let $h$ be $p$-harmonic near a point $x_0$ with
$Dh(x_0)=0$. There exist $r_h\in(0,1)$ and $C_h<\infty$ such that
\begin{equation}\label{eq:logimprove}
 |Dh(x)|\leq C_h|x-x_0|^\ap
 \left(\log\frac1{|x-x_0|}\right)^{-\ap}
 \qquad (0<|x-x_0|<r_h).
\end{equation}
In particular,
\begin{equation}\label{eq:little}
 \lim_{r\downarrow0}r^{-\ap}\sup_{B_r(x_0)}|Dh|=0.
\end{equation}
\end{proposition}
\begin{proof}
Translate and rescale to a $p$-harmonic function $h$ on $B_1$ with
$h(0)=0$ and $Dh(0)=0$. The property $\Pp(p)$ gives local $C^{1,\ap}$
regularity. With $K$ from \eqref{eq:K},
\begin{equation}\label{eq:critgrowth}
 |Dh(y)|\leq K|y|^\ap\qquad (y\in B_{3/4}).
\end{equation}
For small $r>0$, define $L(r)=\log(1/r)$ and $a(r)=L(r)^{1/p}$. Set
$\Phi(x)=a(|x|)x$ for $x\ne0$ and $\Phi(0)=0$. Since $ra(r)\to0$ as
$r\downarrow0$, choose $r_0>0$ so that $L(r)\geq2$ for $0<r<r_0$ and
$\Phi(B_{r_0})\subset B_{1/2}$. Define $u=h\circ\Phi$ on $B_{r_0}$.

\medskip\noindent\emph{The stretching map.}
For $x\ne0$ write $r=|x|$ and $\omega=x/r$. The identity
$a'(r)=-a(r)/(prL(r))$ gives
\begin{equation}\label{eq:Dphi}
 D\Phi=aB,\qquad B=I+E,\qquad E=-\frac{\omega\otimes\omega}{pL}.
\end{equation}
The tangential eigenvalues of $B$ are $1$ and its radial eigenvalue is
$1-1/(pL)$. In particular,
\begin{equation}\label{eq:Dphibounds}
 |E|=\norm{E}_{\mathrm{op}}=\frac1{pL},
 \qquad \frac a2|z|\leq |D\Phi^{\mathsf T}z|\leq a|z|.
\end{equation}
The equality of the two norms follows from the rank of $E$. Differentiate
\eqref{eq:Dphi}, using
\[
 Da=-\frac{a\omega}{prL},\qquad
 D(L^{-1})=\frac{\omega}{rL^2},\qquad
 D\omega=\frac{I-\omega\otimes\omega}{r}.
\]
These formulas give $|DE|\leq C_{n,p}/(rL)$ and hence
\begin{equation}\label{eq:D2phi}
 |D^2\Phi|\leq C_n\bigl(|Da|\,|B|+a|DE|\bigr)
 \leq C_{n,p}\frac{a}{rL}.
\end{equation}

For $x\ne0$, write $y=\Phi(x)$ and $\xi=Dh(y)$. By the chain rule,
\begin{equation}\label{eq:Ducomp}
 Du(x)=D\Phi(x)^{\mathsf T}\xi.
\end{equation}
Integrating \eqref{eq:critgrowth} along the segment from $0$ to $y$
gives $|h(y)|\leq K|y|^{1+\ap}/(1+\ap)$. By \eqref{eq:Dphibounds}
and $(1+\ap)/p=\ap$, it follows that
\begin{align*}
 |u(x)| &\leq \frac{K}{1+\ap}r^{1+\ap}L^\ap,\\
 |Du(x)| &\leq Kr^\ap L^\ap .
\end{align*}
Thus $u(x)=o(r)$ and $Du(x)\to0$ as $x\to0$. Consequently $u\in C^1(B_{r_0})$
with $Du(0)=0$, and $u\in W^{1,p}_{\mathrm{loc}}(B_{r_0})$.

\medskip\noindent\emph{Pointwise bounds off the critical set.}
Let $F=A_p(Du)$ and $Z=\{x\in B_{r_0}:Du(x)=0\}$. Off $Z$, the point $x$
is nonzero and $g=|\xi|>0$ by \eqref{eq:Dphibounds}. In particular, $h$
is smooth near $y$ by Proposition~\ref{prop:classical}. With
$Q=D^2h(y)$, we have
\begin{equation}\label{eq:D2ucomp}
 D^2u=D\Phi^{\mathsf T}QD\Phi+\sum_{\ell=1}^n\xi_\ell D^2\Phi_\ell,
 \qquad DA_p(\xi):Q=0.
\end{equation}
The contraction of the first term with $DA_p(Du)$ contains this
cancellation. To compare the coefficients, let $B_t=I+tE$ and set
\[
 T(t)=B_t\,DA_p(B_t^{\mathsf T}\xi)\,B_t^{\mathsf T}
 \qquad (0\leq t\leq1).
\]
Throughout the path we have $\norm{B_t}_{\mathrm{op}}\leq3/2$ and
$g/2\leq |B_t^{\mathsf T}\xi|\leq3g/2$. Differentiating the three
factors and using \eqref{eq:ellipticity} and \eqref{eq:DDA} gives
\begin{align*}
 \left|\frac{\mathrm d T}{\mathrm dt}\right|
 &\leq C_{n,p}\bigl(|E|g^{p-2}+g^{p-3}|E^{\mathsf T}\xi|\bigr)\\
 &\leq C_{n,p}|E|g^{p-2}.
\end{align*}
By homogeneity and \eqref{eq:D2ucomp}, the contraction is
$a^p T(1):Q=a^p(T(1)-T(0)):Q$. Integrating the derivative bound,
using \eqref{eq:Dphibounds} and then applying \eqref{eq:hessian}, gives
\begin{align*}
 \bigl|DA_p(Du):(D\Phi^{\mathsf T}QD\Phi)\bigr|
 &\leq C_{n,p}\frac{a^p}{L}g^{p-2}|Q|\\
 &\leq C_{n,p}K^{p-1}\frac{a^p}{L}.
\end{align*}
The growth bound \eqref{eq:critgrowth} and $|y|=ar$ imply
$g^{p-1}\leq K^{p-1}ar$. The remaining contraction in
\eqref{eq:D2ucomp} satisfies
\begin{align*}
 \left|DA_p(Du):\sum_{\ell=1}^n\xi_\ell D^2\Phi_\ell\right|
 &\leq C_{n,p}(ag)^{p-2}g\,|D^2\Phi|\\
 &\leq C_{n,p}\frac{a^{p-1}}{rL}g^{p-1}\\
 &\leq C_{n,p}K^{p-1}\frac{a^p}{L}.
\end{align*}
In particular, since $a^p=L$,
\begin{equation}\label{eq:boundedlap}
 |\diver F(x)|=|DA_p(Du):D^2u|\leq C_{n,p}K^{p-1}
 \qquad (x\notin Z).
\end{equation}
The size of the full derivative off $Z$ is controlled by the same
chain rule estimates before cancellation. Explicitly,
\begin{align}
 |DF|
 &\leq C_{n,p}\bigl(a^pg^{p-2}|Q|
                   +a^{p-2}g^{p-1}|D^2\Phi|\bigr)\notag\\
 &\leq C_{n,p}K^{p-1}(L+1).\label{eq:DFlog}
\end{align}

\medskip\noindent\emph{Weak equation across the critical set.}
Take $\eta\in C^\infty(\R)$ with $0\leq\eta\leq1$, $\eta=0$ on $[0,1]$
and $\eta=1$ on $[2,\infty)$. For $\varepsilon>0$, set
\[
 F_\varepsilon=\eta(|F|/\varepsilon)F.
\]
The continuous map $F$ has zero set $Z$. Therefore $F_\varepsilon$
vanishes on a neighborhood of each point of $Z$ and is $C^1$ throughout
$B_{r_0}$. Off $Z$, the chain rule and $\bigl|D(|F|)\bigr|\leq|DF|$ give
\[
 |DF_\varepsilon|\leq(1+2\norm{\eta'}_{L^\infty})|DF|.
\]
Indeed, the cutoff derivative is supported where
$\varepsilon\leq |F|\leq2\varepsilon$. The difference
$|F_\varepsilon-F|$ is at most $2\varepsilon$ everywhere. At each point off
$Z$, $DF_\varepsilon$ eventually equals $DF$. On $Z$ it is zero. The
bound \eqref{eq:DFlog} therefore gives an integrable majorant for these
derivatives, since
\[
 \int_0^{r_0}\rho^{n-1}(1+\log(1/\rho))\,\dd\rho<\infty.
\]
For any $\varphi\in C_c^\infty(B_{r_0})$, apply dominated convergence to
the integration by parts formula for $F_\varepsilon$. The result is
\begin{equation}\label{eq:weakcomp}
 \int_{B_{r_0}} F\cdot D\varphi\dd x
 =\int_{B_{r_0}} f\varphi\dd x,\qquad
 f(x)=
 \begin{cases}
 -\diver F(x),&x\notin Z,\\
 0,&x\in Z.
 \end{cases}
\end{equation}
Here the divergence on $B_{r_0}\setminus Z$ is classical.
By \eqref{eq:boundedlap}, $f\in L^\infty(B_{r_0})$.

\medskip\noindent\emph{Improved decay at the critical point.}
Apply $\Pp(p)$ to \eqref{eq:weakcomp}. Since $Du(0)=0$, we get
$|Du(x)|\leq C_u r^\ap$ for all sufficiently small $r=|x|$. The lower
bound in \eqref{eq:Dphibounds} implies
\[
 |Dh(\Phi(x))|\leq2C_u a(r)^{-1}r^\ap
             =2C_u s^\ap L(r)^{-\ap},
 \qquad s=|\Phi(x)|=a(r)r .
\]
The map $r\mapsto a(r)r$ has derivative $a(r)(1-1/(pL(r)))>0$.
Since $\Phi$ preserves direction, its image contains a ball about $0$.
For sufficiently small $r$ we have
$0<\log(1/s)=L(r)-p^{-1}\log L(r)\leq L(r)$. This gives
\eqref{eq:logimprove} for $x_0=0$.

To undo the initial scaling, if $h$ is defined on $B_R(x_0)$, apply this
bound to $z\mapsto (h(x_0+Rz)-h(x_0))/R$. At $x=x_0+Rz$ its gradient
equals $Dh(x)$ and
\[
 |Dh(x)|\leq C R^{-\ap}|x-x_0|^\ap
       \left(\log\frac{R}{|x-x_0|}\right)^{-\ap}.
\]
For small enough $|x-x_0|$, the logarithm is at least
$\tfrac12\log(1/|x-x_0|)$. This proves \eqref{eq:logimprove} in the stated
form. Taking the supremum over $B_r(x_0)$ gives
\[
 r^{-\ap}\sup_{B_r(x_0)}|Dh|
 \leq C_h\bigl(\log(1/r)\bigr)^{-\ap}\longrightarrow0,
\]
which proves \eqref{eq:little}.
\end{proof}

\subsection{Compactness with affine backgrounds}
To use Proposition~\ref{prop:little} at uniform scales, we retain the
affine part of each normalized solution in its equation. We represent
the affine parameter by a vector in the closed unit ball.

For $p>2$, $DA_p(0)=0$ because $|A_p(z)|/|z|=|z|^{p-2}\to0$
as $z\to0$. The derivative is jointly continuous in $(p,z)$ for $p>2$.
Indeed, on any compact interval $J\subset(2,\infty)$
and for $|z|\leq1$,
\[
 \norm{DA_p(z)}_{\mathrm{op}}\leq(\max J-1)|z|^{\min J-2}.
\]
For $b\in\overline B_1$, put $\tau=1-|b|$ and define
\begin{equation}\label{eq:compactflux}
 \mathcal F_{p,b}(z)=\int_0^1 DA_p(b+s\tau z)z\dd s.
\end{equation}
The flux is jointly continuous in $(p,b,z)$, since the integrand is
continuous and $s$ ranges in a compact interval.

\begin{definition}\label{def:class}
Let $\Aclass$ be the set of $v\in C^1(B_1)$ with
\begin{equation}\label{eq:normclass}
 v(0)=0,\qquad Dv(0)=0,\qquad \sup_{B_1}|Dv|\leq1,
\end{equation}
for which $\diver(\mathcal F_{p,b}(Dv))=0$ weakly in $B_1$ for some
$b\in\overline B_1$.
\end{definition}

When $|b|<1$, set $a=b/\tau$. The fundamental theorem of calculus and
homogeneity give
\begin{align*}
 \mathcal F_{p,b}(z)
 &=\frac{A_p(b+\tau z)-A_p(b)}{\tau}\\
 &=\tau^{p-2}\bigl(A_p(a+z)-A_p(a)\bigr).
\end{align*}
Thus the weak equation for $v$ is
\begin{equation}\label{eq:shifted}
 \diver\bigl(A_p(a+Dv)\bigr)=0.
\end{equation}
Conversely, a solution of \eqref{eq:shifted} with background $a$
has the parameter $b=a/(1+|a|)$. When $|b|=1$, we have
$\mathcal F_{p,b}(z)=DA_p(b)z$, and the equation is
\begin{equation}\label{eq:linearclass}
 \diver\bigl((I+(p-2)b\otimes b)Dv\bigr)=0.
\end{equation}
Both representations give
\begin{equation}\label{eq:compactfluxderivative}
 D_z\mathcal F_{p,b}(z)=DA_p(b+\tau z).
\end{equation}

\begin{lemma}[Compactness with respect to the exponent]\label{lem:compact}
Suppose $p_j\to p_0\in(2,\infty)$ and $v_j\in\mathcal A_{p_j}$. A
subsequence converges in $C^1_{\mathrm{loc}}(B_1)$ to some
$v\in\mathcal A_{p_0}$. In particular, $\Aclass$ is compact in
$C^1_{\mathrm{loc}}(B_1)$ for each fixed $p>2$.
\end{lemma}
\begin{proof}
Discard finitely many terms so that the $p_j$ lie in a compact interval
$J\subset(2,\infty)$ that contains $p_0$. Choose parameters $b_j$ as in
Definition~\ref{def:class} and pass to a subsequence with
$b_j\to b\in\overline B_1$. Put $\tau_j=1-|b_j|$. The normalization gives
$|v_j(x)|\leq |x|$.

If $|b|<1$, then $\inf_j\tau_j>0$ after another finite omission.
By \eqref{eq:shifted}, the functions $h_j(x)=v_j(x)+(b_j/\tau_j)\cdot x$
are $p_j$-harmonic in $B_1$ and uniformly bounded there. For each
$0<r<1$, apply \eqref{eq:classical} on balls $B_{(1-r)/2}(x)$ with
$x\in B_r$. The resulting gradient and H\"older bounds give uniform
$C^{1,\gamma}$ bounds on $B_r$, for some $\gamma$ depending on $n$
and $J$. In passing to the bound on $B_r$, pairs at distance less than
$(1-r)/4$ belong to a common smaller ball where the H\"older bound
applies, and the gradient bound controls larger distances.
Subtracting the affine functions gives local $C^1$ precompactness of
$v_j$.

If $|b|=1$, then $|b_j|\geq3/4$ for all large $j$ and
\[
 \tfrac12\leq |b_j|-\tau_j
 \leq |b_j+\tau_j Dv_j|
 \leq |b_j|+\tau_j=1.
\]
For $\tau_j>0$, the shifted $p_j$-harmonic function has a nonvanishing
gradient and is smooth by Proposition~\ref{prop:classical}. For
$\tau_j=0$, the constant-coefficient equation \eqref{eq:linearclass}
gives smoothness. In both cases, differentiating the weak equation
using \eqref{eq:compactfluxderivative} shows that $\partial_i v_j$
satisfies a homogeneous divergence-form equation with coefficient
matrix
\begin{equation}\label{eq:Bj}
 B_j=DA_{p_j}(b_j+\tau_j Dv_j).
\end{equation}
By \eqref{eq:ellipticity}, its ellipticity bounds are
\[
 2^{-(\max J-2)}|\zeta|^2
 \leq B_j\zeta\cdot\zeta
 \leq(\max J-1)|\zeta|^2
 \qquad(\zeta\in\R^n).
\]
Since $\norm{\partial_i v_j}_{L^\infty(B_1)}\leq1$, the
De Giorgi--Nash estimate gives a common interior H\"older bound for the
gradients. This again gives local $C^1$ precompactness.

In either case, choose a subsequence with $v_j\to v$ in
$C^1_{\mathrm{loc}}(B_1)$. The normalization passes to the limit and
joint continuity of the flux gives
$\mathcal F_{p_j,b_j}(Dv_j)\to\mathcal F_{p_0,b}(Dv)$ locally uniformly.
Passing to the limit against any compactly supported test function gives
$\diver(\mathcal F_{p_0,b}(Dv))=0$ weakly. Hence $v\in\mathcal A_{p_0}$.
For fixed $p$, the local $C^1$ topology is metrizable, so sequential
compactness gives compactness.
\end{proof}

\begin{lemma}[Rescaling invariance]\label{lem:scale}
For $v\in\Aclass$, write
\begin{equation}\label{eq:M}
 M_v(r)=\sup_{B_r}|Dv|\qquad(0<r\leq1).
\end{equation}
If $0<R\leq1$ and $M_v(R)>0$, then
\begin{equation}\label{eq:vR}
 v_R(x)=\frac{v(Rx)}{R M_v(R)}\qquad(x\in B_1)
\end{equation}
belongs to $\Aclass$.
\end{lemma}
\begin{proof}
Write $m=M_v(R)$ and let $b$ be a parameter for $v$. By
$Dv_R(x)=Dv(Rx)/m$, the function $v_R$ satisfies \eqref{eq:normclass}.
With $\tau=1-|b|$, put $d=|b|+\tau m$ and
\[
 b_R=\frac b d,\qquad \tau_R=1-|b_R|=\frac{\tau m}{d}.
\]
Since $0<m\leq1$, we have $0<d$ and $|b_R|\leq1$. The formula gives
$b_R=0$ when $b=0$, and $b_R=b$ when $|b|=1$. For $0\leq s\leq1$,
\[
 b_R+s\tau_R Dv_R(x)=\frac{b+s\tau Dv(Rx)}d.
\]
Thus \eqref{eq:compactflux} and homogeneity of $DA_p$ give
\[
 \mathcal F_{p,b_R}(Dv_R(x))
 =d^{2-p}m^{-1}\mathcal F_{p,b}(Dv(Rx)).
\]
For $\varphi\in C_c^\infty(B_1)$, the function $\psi(y)=\varphi(y/R)$
on $B_R$ extends by zero to a test function in $B_1$. Changing variables,
\begin{align*}
 \int_{B_1}\mathcal F_{p,b_R}(Dv_R)\cdot D\varphi\dd x
 &=d^{2-p}m^{-1}R^{1-n}
   \int_{B_R}\mathcal F_{p,b}(Dv)\cdot D\psi\dd y\\
 &=0.
\end{align*}
Hence $v_R\in\Aclass$.
\end{proof}

\subsection{Decay at finitely many scales}
\begin{lemma}[Finite scales imply a uniform exponent]\label{lem:iterate}
Let $0<\sigma<1$. Suppose there are finitely many radii
$r_1,\ldots,r_N\in(0,1/2)$ such that for every $v\in\Aclass$ some $r_i$
satisfies
\begin{equation}\label{eq:contraction}
 M_v(r_i)\leq r_i^\sigma.
\end{equation}
Let $r_{\min}=\min_i r_i$. Then
\begin{equation}\label{eq:allr}
 M_v(r)\leq r_{\min}^{-\sigma}r^\sigma
 \qquad(0<r<1,\ v\in\Aclass).
\end{equation}
\end{lemma}
\begin{proof}
Fix $v\in\Aclass$ and set $R_0=1$. Whenever $M_v(R_k)>0$, apply
\eqref{eq:contraction} to $v_{R_k}$ from Lemma~\ref{lem:scale}. Choose
an index $i_k$ for which it holds and set $R_{k+1}=r_{i_k}R_k$. By
\eqref{eq:vR},
\begin{align}
 M_v(R_{k+1})
 &=M_v(R_k)M_{v_{R_k}}(r_{i_k})\notag\\
 &\leq M_v(R_k)\left(\frac{R_{k+1}}{R_k}\right)^\sigma.
 \label{eq:iteration}
\end{align}
Since $M_v(1)\leq1$, induction yields $M_v(R_k)\leq R_k^\sigma$ for
every radius constructed. These radii satisfy
\[
 r_{\min}R_k\leq R_{k+1}<\tfrac12 R_k.
\]
If the iteration stops, $M_v$ is zero at and below the last radius.
Otherwise $R_k\downarrow0$. For every remaining $r\in(0,1)$ there is
an index $k$ with $R_{k+1}\leq r<R_k$. By monotonicity,
\[
 M_v(r)\leq M_v(R_k)\leq R_k^\sigma
 \leq r_{\min}^{-\sigma}r^\sigma.
\]
This proves \eqref{eq:allr}.
\end{proof}

\begin{lemma}[From centered decay to an interior estimate]\label{lem:interior}
Suppose $M_v(r)\leq C_0r^\sigma$ for all $v\in\Aclass$ and $0<r<1$,
where $0<\sigma<1$. Then the estimate \eqref{eq:strict} holds with a
constant depending only on $n,p,C_0,\sigma$. If the centered bound holds
with common $C_0$ and $\sigma$ on a compact interval of exponents, the
constant in the interior estimate is uniform on that interval.
\end{lemma}
\begin{proof}
Let $h$ be bounded and $p$-harmonic in $B_1$. By \eqref{eq:classical},
\[
 L_h=\norm{Dh}_{L^\infty(B_{3/4})}
 \leq C_{n,p}\norm{h}_{L^\infty(B_1)}.
\]
If $L_h=0$, the gradient seminorm on $B_{1/2}$ vanishes. Otherwise
take $R=1/4$ and $M=2L_h$. Fix $x\in B_{1/2}$, so that
$B_R(x)\subset B_{3/4}$, and set
\[
 v_x(z)=\frac{h(x+Rz)-h(x)-R Dh(x)\cdot z}{RM}
 \qquad(z\in B_1).
\]
The normalization \eqref{eq:normclass} follows from
\[
 Dv_x(z)=\frac{Dh(x+Rz)-Dh(x)}M,\qquad
 \sup_{B_1}|Dv_x|\leq \frac{2L_h}M=1.
\]
With $a=Dh(x)/M$, the function $v_x+a\cdot z$ is $p$-harmonic by
\eqref{eq:scalingweak}. Thus $v_x$ satisfies \eqref{eq:shifted} and
belongs to $\Aclass$.

For $y\in B_{1/2}$ with $0<|y-x|<R/2$, write $z=(y-x)/R$. Apply the
centered estimate on $B_s$ for $|z|<s<1$ and let $s\downarrow |z|$.
Then
\[
 |Dh(y)-Dh(x)|=M|Dv_x(z)|
 \leq MC_0R^{-\sigma}|y-x|^\sigma.
\]
For $|y-x|\geq R/2$ we have
\[
 |Dh(y)-Dh(x)|\leq 2L_h
 \leq 2L_h(2/R)^\sigma|y-x|^\sigma.
\]
The two bounds yield
\begin{align*}
 \seminorm{Dh}{C^{0,\sigma}(B_{1/2})}
 &\leq 2L_hR^{-\sigma}\max\{C_0,2^\sigma\}\\
 &\leq 2\,4^\sigma C_{n,p}\max\{C_0,2^\sigma\}
        \norm{h}_{L^\infty(B_1)}.
\end{align*}
For $p$ in a compact interval, Proposition~\ref{prop:classical}
provides a common bound for $C_{n,p}$.
\end{proof}

\subsection{A common strict exponent for nearby parameters}
\begin{proof}[Proofs of Theorems~\ref{thm:equiv} and~\ref{thm:open}]
Proposition~\ref{prop:ATU} gives $\Sp(p)\Rightarrow\Pp(p)$. To prove
the reverse implication and openness, fix $p_0\in\Gp$ and write
$\alpha_0=\alpha_{p_0}$. For every $v\in\mathcal A_{p_0}$,
\begin{equation}\label{eq:littleclass}
 \lim_{r\downarrow0}r^{-\alpha_0}M_v(r)=0.
\end{equation}
To see this, choose a parameter $b$ for $v$. If $b=0$, then $v$ is
$p_0$-harmonic and $Dv(0)=0$, so Proposition~\ref{prop:little}
applies. If $0<|b|<1$, the shifted $p_0$-harmonic function has
gradient $a=b/(1-|b|)\ne0$ at the origin and is smooth near it.
If $|b|=1$, smoothness follows from \eqref{eq:linearclass}. In the
last two cases boundedness of $D^2v$ in a smaller ball gives
$M_v(r)\leq C_vr$ for sufficiently small $r$, which proves
\eqref{eq:littleclass} since $\alpha_0<1$.

For $r\in(0,1/2)$, define
\[
 \mathcal U_r=\{v\in\mathcal A_{p_0}:M_v(r)<\tfrac12 r^{\alpha_0}\}.
\]
The bound
\[
 |M_v(r)-M_w(r)|\leq\sup_{\overline B_r}|Dv-Dw|
\]
makes each $\mathcal U_r$ relatively open, and
\eqref{eq:littleclass} shows that these sets cover $\mathcal A_{p_0}$.
Lemma~\ref{lem:compact} yields a finite subcover.
\begin{equation}\label{eq:cover}
 \mathcal A_{p_0}=\bigcup_{i=1}^N\mathcal U_{r_i},
 \qquad r_1,\ldots,r_N\in(0,1/2).
\end{equation}
Set $r_{\min}=\min_i r_i$ and choose
\begin{equation}\label{eq:eps}
 0<\varepsilon<\min\left\{1-\alpha_0,\frac{\log2}{\log(1/r_{\min})}\right\},
 \qquad \sigma=\alpha_0+\varepsilon.
\end{equation}
We have $r_i^\varepsilon\geq r_{\min}^\varepsilon>1/2$ for every $i$.
Thus, for each $v\in\mathcal A_{p_0}$, some $i$ satisfies
$M_v(r_i)<\frac12r_i^{\alpha_0}<r_i^\sigma$.

The same radii and exponent work throughout a neighborhood of $p_0$.
Indeed, if this failed, we could choose $p_j\to p_0$ and
$v_j\in\mathcal A_{p_j}$ with $M_{v_j}(r_i)\geq r_i^\sigma$ for
all $i$. Lemma~\ref{lem:compact} gives a subsequence converging to
$v\in\mathcal A_{p_0}$ in $C^1_{\mathrm{loc}}(B_1)$. Continuity of
$M_v(r_i)$ gives $M_v(r_i)\geq r_i^\sigma$ for all $i$, a contradiction.
There is therefore $\delta_1>0$ such that
\begin{equation}\label{eq:nearby}
 \min_{1\leq i\leq N}r_i^{-\sigma}M_v(r_i)<1
 \qquad(v\in\Aclass,\ p>2,\ |p-p_0|<\delta_1).
\end{equation}
Choose
\[
 \delta=\tfrac12\min\{\delta_1,p_0-2,p_0-1-1/\sigma\}>0,
 \qquad J=[p_0-\delta,p_0+\delta].
\]
For all $p\in J$, we have $p>2$ and $p-1>1/\sigma$, so $\ap<\sigma$.
By \eqref{eq:nearby}, Lemma~\ref{lem:iterate} applies at every $p\in J$
with the same radii and exponent. It gives
\begin{equation}\label{eq:strictcenter}
 M_v(r)\leq r_{\min}^{-\sigma}r^\sigma
 \qquad(0<r<1,\ v\in\Aclass,\ p\in J).
\end{equation}
Lemma~\ref{lem:interior} gives \eqref{eq:strict} throughout $J$ with
common $\sigma$ and a common constant. At $p_0$ this proves
$\Pp(p_0)\Rightarrow\Sp(p_0)$, completing Theorem~\ref{thm:equiv}.
Proposition~\ref{prop:ATU} also gives $\Pp(p)$ for every $p\in J$, which
proves Theorem~\ref{thm:open}.
\end{proof}

\section{Consequences for continuation and entire solutions}
\begin{proof}[Proof of Corollary~\ref{cor:I}]
Let $t\in\Ip$. Then $(2,t]\subset\Gp$ and, by
Theorem~\ref{thm:open}, there is $\eta>0$ such that
$(t-\eta,t+\eta)\subset\Gp$. Combining the two inclusions yields
\[
 (2,t+\eta/2]\subset\Gp.
\]
The definition of $\Ip$ now gives $(2,t+\eta/2]\subset\Ip$, proving
relative openness.

Suppose $\Ip$ is nonempty and $p_*=\sup\Ip<\infty$. For each
$s\in(2,p_*)$, there is $t\in\Ip$ with $s<t$. Then $(2,s]\subset\Gp$,
so $s\in\Ip$. Relative openness excludes $p_*$ from $\Ip$ and
therefore $\Ip=(2,p_*)$. If $p_*\in\Gp$, openness of $\Gp$ at $p_*$
and $(2,p_*)\subset\Gp$ would give $(2,p_*+\varepsilon]\subset\Gp$
for some $\varepsilon>0$. This contradicts $p_*=\sup\Ip$.
\end{proof}

\begin{proof}[Proof of Corollary~\ref{cor:liouville}]
Since $p\in\Gp$, Theorem~\ref{thm:equiv} gives an exponent
$\sigma>\ap$ and a constant $C$ for \eqref{eq:strict}. For $R\geq2$,
set
\[
 h_R(x)=\frac{h(Rx)-h(0)}{R}\qquad(x\in B_1).
\]
By \eqref{eq:scalingweak}, $h_R$ is $p$-harmonic and $Dh_R(x)=Dh(Rx)$.
Integrating the gradient along
segments from the origin and using \eqref{eq:liouvillegrowth}, we get
\[
 \norm{h_R}{L^\infty(B_1)}
 \leq \sup_{B_R}|Dh|
 \leq K(1+R)^{\ap}.
\]
Estimate \eqref{eq:strict} and rescaling give
\begin{align*}
 \seminorm{Dh}{C^{0,\sigma}(B_{R/2})}
 &=R^{-\sigma}\seminorm{Dh_R}{C^{0,\sigma}(B_{1/2})}\\
 &\leq CK R^{-\sigma}(1+R)^{\ap}.
\end{align*}
For fixed $x,y\in\R^n$, choose $R$ large enough that
$x,y\in B_{R/2}$. The bound tends to zero as $R\to\infty$ because
$\sigma>\ap$. Thus $Dh(x)=Dh(y)$, and $h$ is affine.
\end{proof}

\begin{remark}[Scope of continuation in $p$]
The near-$2$ result of Lee and Lee \cite[Theorem~1.2]{LeeLee}
implies $\Ip\ne\varnothing$ in every fixed dimension $n\geq2$.
If the initial interval has a finite supremum, Corollary~\ref{cor:I}
places that endpoint outside $\Gp$. An argument that extends the
initial interval to all $p>2$ therefore needs additional control at
a putative finite endpoint.
\end{remark}

\medskip
\noindent\textbf{Acknowledgments.}
Peihe Wang is supported by the National Natural Science Foundation
of Shandong Province (Grant No.~ZR2026MS0039). Hua Zhu is supported
by the National Natural Science Foundation of China
(Grant Nos.~12501273 and 12661041).

\medskip
\noindent\textbf{Declaration on generative AI assistance}

Generative AI tools were used to assist with mathematical reasoning,
manuscript drafting, and language refinement. The authors are responsible
for verifying the mathematical arguments and for the final content of the
manuscript.

\clearpage
\begingroup
\raggedright

\endgroup
\end{document}